\documentclass[11pt]{article}
\usepackage[T1]{fontenc}
\usepackage{amsmath,amssymb,amsthm,mathtools}
\usepackage[a4paper,margin=27mm]{geometry}

\usepackage{needspace}
\usepackage[backend=biber,style=alphabetic,maxalphanames=99,maxbibnames=99,giveninits=true,isbn=false]{biblatex}
\DeclareSourcemap{\maps[datatype=bibtex]{\map{
  \step[fieldsource=entrykey,match=\regexp{^FFLe$},final]
  \step[fieldset=label,fieldvalue={FlFL}]}}}
\DeclareLabelalphaTemplate{%
  \labelelement{%
    \field{label}%
    \field[strwidth=3,strside=left,ifnames=1]{labelname}%
    \field[strwidth=1,strside=left]{labelname}}%
  \labelelement{\field[strwidth=2,strside=right]{year}}}
\usepackage[hidelinks]{hyperref}
\allowdisplaybreaks[2]
\newtheorem{theorem}{Theorem}[section]
\newtheorem{intheorem}{Theorem}
\newtheorem*{recalledtheorem}{Theorem~\ref{\recalledlabel}}
\newcommand{\recalltheorem}[2]{%
  \begingroup\def\recalledlabel{#1}%
  \begin{recalledtheorem}#2\end{recalledtheorem}%
  \endgroup}
\renewcommand{\theintheorem}{\Alph{intheorem}}
\newtheorem{lemma}[theorem]{Lemma}

\newtheorem{proposition}[theorem]{Proposition}
\newtheorem{conjecture}[theorem]{Conjecture}
\theoremstyle{definition}
\newtheorem{definition}[theorem]{Definition}
\theoremstyle{remark}

\theoremstyle{plain}
\newcommand{\C}{\mathbb C}
\newcommand{\g}{\mathfrak g}
\newcommand{\borel}{\mathfrak b}
\newcommand{\npos}{\mathfrak n^+}
\newcommand{\nneg}{\mathfrak n^-}
\newcommand{\hfr}{\mathfrak h}
\newcommand{\cL}{\mathcal L}
\newcommand{\cO}{\mathcal O}
\newcommand{\gr}{\operatorname{gr}}
\newcommand{\PBW}{\mathrm{PBW}}
\newcommand{\Sym}{\operatorname{Sym}}
\newcommand{\Ind}{\operatorname{Ind}}
\newcommand{\Hom}{\operatorname{Hom}}
\newcommand{\Cox}{\operatorname{Cox}}
\newcommand{\Frac}{\operatorname{Frac}}
\DeclareMathOperator{\Spec}{Spec}
\hypersetup{pdftitle={The dual fusion algebra: Algebraic properties and Schur positivity},pdfauthor={Ghislain Fourier}}
\title{\textbf{The dual fusion algebra:\\[2pt]Algebraic properties and Schur positivity}}
\author{Ghislain Fourier}
\date{}
\begin{document}
\maketitle
\begin{abstract}
Let $\g$ be a finite-dimensional complex semisimple Lie algebra with flag variety $G/B$.
We introduce the dual fusion algebra, whose component of bidegree $(\lambda,\mu)$ is the dual of the fusion product of two simple evaluation modules of highest weights $\lambda$ and $\mu$.
We identify this algebra with the associated graded algebra of the Cox ring of $G/B\times G/B$ for the filtration by order of vanishing along the diagonal.
In types $A_n$ and $C_n$ we prove that the dual fusion algebra is a finitely generated normal Gorenstein domain.
In these types we use the Cohen--Macaulay property to settle E.~Feigin's conjecture on the defining relations of the fusion product for arbitrary pairs of dominant integral weights.
In type $A_n$ we prove a graded refinement of the Schur positivity conjecture of Lam, Postnikov and Pylyavskyy, whose ungraded form was recently proved by Speyer.
We establish the analogous graded result in type $C_n$.
In both types we also realize every local Weyl module for $\g\otimes\C[t]/(t^2)$ as a fusion product of two simple evaluation modules.
\end{abstract}
\noindent{\small \textit{2020 Mathematics Subject Classification.} Primary 17B10, 17B65.
Secondary 05E10, 14M15.}

\section{Introduction}

Let $\g$ be a finite-dimensional complex semisimple Lie algebra and $P^+$ its set of dominant integral weights.
For $\lambda\in P^+$, write $V(\lambda)$ for the simple module of highest weight $\lambda$.
When $\lambda+\mu$ is fixed, how do the multiplicities in $V(\lambda)\otimes V(\mu)$ vary with the two summands?
We study the graded version of this question for the fusion product $F_{\lambda,\mu}$ introduced by B.~Feigin and S.~Loktev \cite[\S1]{FL}.
To construct it, we let the current algebra $\g[t]=\g\otimes_\C\C[t]$ act on $V(\lambda)$ and $V(\mu)$ by evaluation at distinct points $a,b\in\C$, respectively.
With $\deg(x\otimes t^r)=r$, we filter the tensor product by total degree starting from the tensor of highest weight vectors and then take the associated graded module.
One of Feigin and Loktev's original motivations was to obtain generalized Kostka polynomials, which for two factors in type~$A$ are $q$-analogues of the Littlewood--Richardson coefficients.
The fusion product $F_{\lambda,\mu}$ is independent of $a,b$ and has the same $\g$-character as $V(\lambda)\otimes V(\mu)$.
Counting each copy of $V(\nu)$ in the degree-$d$ component $F_{\lambda,\mu}[d]$ with weight $q^d$ gives a $q$-analogue of its tensor product multiplicity.

To study the defining relations of all $F_{\lambda,\mu}$ at once, we take the flag variety as our model.
Let $G$ be the simply connected group with Lie algebra $\g$ and $B$ a Borel subgroup.
By the Borel--Weil theorem, the multihomogeneous coordinate ring of $G/B$ is
\[
 \Cox(G/B)\cong\bigoplus_{\lambda\in P^+}V(\lambda)^*.
\]
Multiplication is dual to the Cartan inclusion $V(\nu+\eta)\hookrightarrow V(\nu)\otimes V(\eta)$ of the highest weight summand.
This ring is a finitely generated normal Gorenstein domain.

Replacing the simple modules by fusion products of two simple evaluation modules leads us to the \emph{dual fusion algebra}
\[
 \mathcal A=\bigoplus_{\lambda,\mu\in P^+}\mathcal A_{\lambda,\mu},\qquad
 \mathcal A_{\lambda,\mu}=F_{\lambda,\mu}^*=\bigoplus_{d\ge0}F_{\lambda,\mu}[d]^*.
\]
In Section~\ref{subsec:multiplication} we use the tensor product filtration to show that the Cartan inclusions at $a$ and $b$ induce a graded $\g[t]$-map
\[
 F_{\lambda+\lambda',\mu+\mu'}\longrightarrow F_{\lambda,\mu}\otimes F_{\lambda',\mu'}.
\]
Its dual defines multiplication on $\mathcal A$, adding both the bidegrees and the fusion degrees.

Since $F_{\lambda,0}\cong V(\lambda)$, setting $\mu=0$ recovers $\Cox(G/B)$.
Is the dual fusion algebra also a finitely generated normal Gorenstein domain?

\Needspace{12\baselineskip}
\begin{intheorem}\label{main:algebra}
Let $\mathfrak g$ be a finite-dimensional complex semisimple Lie algebra.
\begin{enumerate}
\renewcommand{\theenumi}{\theintheorem(\roman{enumi})}
\renewcommand{\labelenumi}{\textup{(\roman{enumi})}}
\setlength{\itemsep}{0pt}\setlength{\parskip}{0pt}
\item\label{main:domain} The dual fusion algebra $\mathcal A$ is an integral domain.
\end{enumerate}
Suppose in addition that $\g$ is of type $A_n$ or $C_n$.
\begin{enumerate}
\renewcommand{\theenumi}{\theintheorem(\roman{enumi})}
\renewcommand{\labelenumi}{\textup{(\roman{enumi})}}
\setlength{\itemsep}{0pt}\setlength{\parskip}{0pt}
\setcounter{enumi}{1}
\item\label{main:gorenstein} $\mathcal A$ is finitely generated and Gorenstein, hence Cohen--Macaulay.
\item\label{main:normality} $\mathcal A$ is normal.
\end{enumerate}
\end{intheorem}

Hague related the fusion filtration in positive characteristic to vanishing along the diagonal in $G/B\times G/B$ \cite[Proposition~3.3 and \S3.4]{Hague}.
Over $\C$, Lemma~\ref{jets} identifies $\mathcal A$ with the associated graded ring for this filtration on the Cox ring.
Here we need the identification for all pairs of weights simultaneously, including its compatibility with multiplication.
In types $A_n$ and $C_n$ with $n\ge2$, the blow-up along the diagonal is of Fano type and $\mathcal A$ is the quotient of its Cox ring by the canonical section of the exceptional divisor.
For $G=\mathrm{SL}_2$ the diagonal in $\mathbb P^1\times\mathbb P^1$ is cut out by a single determinant, so $\mathcal A\cong\C[x_1,x_2,y_1,y_2,z]/(x_1y_2-x_2y_1)$, with $z$ of fusion degree one.

Theorem~\ref{main:domain}, Lemma~\ref{upper}(i)--(ii), Lemma~\ref{jets} and Proposition~\ref{large} hold in every type.
The restriction to types $A_n$ and $C_n$ comes from the generators of the PBW ideals in Theorem~\ref{thm:pbw-annihilator} and the explicit factorization of the splitting section in the proof of Lemma~\ref{lem:flag-section}.

\medskip\noindent\textbf{Defining relations.}
In 2008, E.~Feigin proposed the following presentation in private communication (see \cite[Conjecture~2.3]{FFLe}).
Let $M_{\lambda,\mu}$ be the cyclic $\g\otimes(\C[t]/(t^2))$-module defined by the following relations on a generator $v$ of degree zero.
For $\g\otimes 1$ we impose on $v$ the defining relations of the highest weight vector of $V(\lambda+\mu)$.
For $\g\otimes t$ we impose $(\borel\otimes t)v=0$, where $\borel=\operatorname{Lie}(B)$, and
\[
 (f_\alpha\otimes t)^{1+r_{\lambda,\mu}(\alpha)}v=0,\qquad
 r_{\lambda,\mu}(\alpha)=\min\{\lambda(h_\alpha),\mu(h_\alpha)\}\quad(\alpha>0),
\]
where $h_\alpha$ is the coroot and $f_\alpha$ a negative root vector (see \eqref{rel}).
\newcommand{\fusionpresentation}{%
Let $\g$ be of type $A_n$ or $C_n$.
For all dominant integral weights $\lambda,\mu$, the canonical surjection
\begin{equation*}
 \pi_{\lambda,\mu}:M_{\lambda,\mu}\twoheadrightarrow F_{\lambda,\mu}
\end{equation*}
is an isomorphism of graded $\g[t]$-modules.%
}
\begin{intheorem}\label{main}
\fusionpresentation
\end{intheorem}

For fixed $\lambda+\mu$, only the exponents $1+r_{\lambda,\mu}(\alpha)$ vary.
Decreasing them gives a graded quotient, so no multiplicity can increase in any degree.

Put $S=\Sym(\g/\borel)$ and let $J_\nu\subset S$ be the annihilator of the highest weight vector in the Poincar\'e--Birkhoff--Witt (PBW) graded module of highest weight $\nu$.
To use the Cohen--Macaulay property of $\mathcal A$, we interpret the dual of $\pi_{\lambda,\mu}$ as an inclusion of spaces of sections on $G/B$ (Lemma~\ref{upper}),
\[
 \mathcal A_{\lambda,\mu}=F_{\lambda,\mu}^*\hookrightarrow H_{\lambda,\mu}\cong M_{\lambda,\mu}^*.
\]
Here $H_{\lambda,\mu}$ is the space of sections of the homogeneous bundle with fibre $\C_{-\lambda-\mu}\otimes(S/(J_\lambda+J_\mu))^*$, where $\C_\eta$ denotes the $B$-character of weight $\eta$.

This inclusion is an equality when one weight is sufficiently large relative to the other.
Let $\omega_1,\ldots,\omega_n$ be the fundamental weights and put $\rho=\omega_1+\cdots+\omega_n$.
For $\varphi\in H_{\lambda,\mu}$ and any nonzero $s\in\mathcal A_{\rho,0}\cup\mathcal A_{0,\rho}$ we therefore have $s^k\varphi\in\mathcal A$ for $k\gg0$.
Thus $\varphi=(s^k\varphi)/s^k$ is a rational function on $\Spec\mathcal A$, regular wherever some $s$ is nonzero.
Since $\mathcal A$ is Cohen--Macaulay, it suffices to show that the common zero locus of these sections has codimension at least two.
The Pl\"ucker relations force any prime containing all such $s$ to contain the initial forms of two distinct factors of an anticanonical section on $G/B\times G/B$.
Using the Frobenius splitting defined by this section, we show that the two initial forms constitute a regular sequence, so the prime has height at least two.

The presentation was known for arbitrary dominant weights in type $A_1$ \cite{FF} and in types $A_2$ and $C_2$ \cite{BK}.
In type $A_n$ the author proved the case where $\lambda$ is sufficiently large relative to $\mu$ \cite{Four}.
Naoi obtained defining relations and surjections between fusion products for multiples of a fixed fundamental weight in type $A_n$ \cite{NaoiRect}.

\medskip\noindent\textbf{Applications of the presentation.}
For $\lambda+\mu=\lambda'+\mu'$, when does each simple module occur at least as often in $V(\lambda)\otimes V(\mu)$ as in $V(\lambda')\otimes V(\mu')$?
In type $A$ this asks when $s_\lambda s_\mu-s_{\lambda'}s_{\mu'}$ is \emph{Schur positive}, i.e.\ has nonnegative coefficients in the Schur basis.
Here $s_\lambda$ is the Schur polynomial of the partition corresponding to $\lambda$ with last part zero.

Okounkov asked whether his log-concavity inequality for skew Schur functions in the monomial basis holds in the Schur basis \cite[p.~269]{Okounkov}.
Lam, Postnikov and Pylyavskyy proved this \cite{LPP}.

Their more general conjecture predicts that $s_\lambda s_\mu-s_{\lambda'}s_{\mu'}$ is Schur positive whenever $\lambda+\mu=\lambda'+\mu'$ and $\lambda,\mu$ lie in the minimal alcoved polytope containing $\lambda'$ and $\mu'$ \cite[Conjecture~1]{DP}.
A partition $\nu=(\nu_1,\nu_2,\ldots)$ lies in this polytope precisely when, for every $i<j$, the difference $\nu_i-\nu_j$ lies in the closed interval with endpoints $\lambda'_i-\lambda'_j$ and $\mu'_i-\mu'_j$.
This defines a partial order on unordered pairs with fixed sum, with $(\lambda,\mu)$ the larger pair.

Dobrovolska and Pylyavskyy proved the inclusion of supports \cite{DP}.
Chari, the author and Sagaki extended the order to arbitrary simple Lie algebras and proved strict dimension growth along it \cite{CFS}.
For simple Lie algebras, Biswal and Gaussent proved Schur positivity under the additional hypothesis that $\lambda+w\mu$ is dominant for every Weyl group element $w$ for each of the two pairs under comparison \cite{BiswalGaussent}.

We use the same type $A_n$ alcoved polytope in both types, writing each weight $\nu$ in partition coordinates $(\nu_1,\ldots,\nu_n,0)$ with $\nu_i-\nu_{i+1}=\nu(h_i)$ for $1\le i\le n$, where $h_i$ is the $i$-th simple coroot.
Theorem~\ref{main} gives a graded version because only the exponents for consecutive sums of simple coroots are needed (Lemma~\ref{upper}).

\newcommand{\fusionpositivity}{%
Let $\g$ be of type $A_n$ or $C_n$ and let $\lambda,\mu,\lambda',\mu'\in P^+$ with $\lambda+\mu=\lambda'+\mu'$.
Suppose that, in partition coordinates, $\lambda$ and $\mu$ lie in the minimal type $A_n$ alcoved polytope containing $\lambda'$ and $\mu'$.
Then there is a surjection of graded $\g[t]$-modules
\[
 F_{\lambda,\mu}\twoheadrightarrow F_{\lambda',\mu'}
\]
sending the cyclic generator to the cyclic generator.
Writing $[M:V(\nu)]$ for the multiplicity of $V(\nu)$ in a $\g$-module $M$, we have, for all $d\ge0$ and $\nu\in P^+$,
\[
 [F_{\lambda,\mu}[d]:V(\nu)]\ge [F_{\lambda',\mu'}[d]:V(\nu)].
\]
In type $A_n$ the difference $s_\lambda s_\mu-s_{\lambda'}s_{\mu'}$ is Schur positive.
In type $C_n$ the character difference
\[
 \operatorname{ch}V(\lambda)\operatorname{ch}V(\mu)
 -\operatorname{ch}V(\lambda')\operatorname{ch}V(\mu')
\]
is a nonnegative integer combination of symplectic Schur polynomials.%
}
\begin{intheorem}\label{main:positivity}
\fusionpositivity
\end{intheorem}
Writing $K_{\lambda,\mu}^{\nu}(q)=\sum_{d\ge0}[F_{\lambda,\mu}[d]:V(\nu)]q^d$, we obtain
\[
 K_{\lambda,\mu}^{\nu}(q)-K_{\lambda',\mu'}^{\nu}(q)\in\mathbb Z_{\ge0}[q].
\]
While Theorem~\ref{main:positivity} establishes the coefficientwise monotonicity of these polynomials, the original problem of finding a combinatorial formula for the graded Littlewood--Richardson coefficients remains open in general.
At $q=1$ we recover in type $A_n$ the Schur positivity conjecture of Lam, Postnikov and Pylyavskyy, proved by Speyer \cite{Speyer}.
The graded surjection gives an independent proof and identifies each coefficient of the difference as a multiplicity in its kernel.
In type $C_n$, the ungraded statement proves the two-factor symplectic case conjectured in \cite{FourOrder}.
Le and Nguyen proved the corresponding positivity for universal symplectic characters, whose structure constants are the stable tensor product multiplicities \cite{LeNguyen}.

Our second application concerns local Weyl modules.
Chari and Pressley introduced Weyl modules for loop algebras \cite{CP}, and Feigin and Loktev defined local Weyl modules for $\g\otimes A$ with $A$ commutative \cite{FLWeyl}.
For $A=\C[t]$ the local Weyl module of highest weight $\lambda$ is a fusion product of the local Weyl modules for its fundamental summands \cite{CL,FL07,NaoiWeylFusion}.

For $A=\C[t]/(t^2)$ we obtain a fusion product of two simple evaluation modules.
Write $W_2(\lambda)$ for the largest quotient of the local Weyl module for $\g[t]$ on which $\g\otimes t^2\C[t]$ acts trivially.

\newcommand{\fusionweyl}{%
Let $\g$ be of type $A_n$ or $C_n$ and write $\lambda\in P^+$ as $\lambda=\omega_{i_1}+\cdots+\omega_{i_r}$ with $i_1\le\cdots\le i_r$.
Put $\lambda^+=\sum_{k\ \mathrm{odd}}\omega_{i_k}$ and $\lambda^-=\sum_{k\ \mathrm{even}}\omega_{i_k}$.
Then, as graded $\g[t]$-modules,
\[
 W_2(\lambda)\cong F_{\lambda^+,\lambda^-}.
\]%
}
\begin{intheorem}\label{main:weyl}
\fusionweyl
\end{intheorem}
\noindent In type $A_n$ this proves the conjecture formulated in \cite[Conjecture~4.6]{FFLe}.
This was known for $A_1, A_2$ by \cite{KusLittelmann,BK,Four} and for some classes of weights by \cite{FMM}.\par\bigskip

\noindent Sections~\ref{section:prelim}--\ref{subsec:gorenstein} establish parts (i) and (ii) of Theorem~\ref{main:algebra}.
We prove normality in Section~\ref{section:descent} after Theorem~\ref{main}, since the final step requires the equality $\mathcal A_{\lambda,\mu}=H_{\lambda,\mu}$ obtained in its proof.
Section~\ref{section:proofs} gives the applications.\par\bigskip

\noindent\textbf{Acknowledgements.}
The author would like to thank Xin Fang, Evgeny Feigin and Deniz Kus for many fruitful discussions over the years that have contributed to this work.
The author gratefully acknowledges financial support by the DFG -- Project-ID 286237555 -- TRR 195.

\section{Preliminaries and notation}\label{section:prelim}
\subsection{Roots and weights}
Throughout, $\g$ denotes a finite-dimensional complex semisimple Lie algebra of rank $n$ unless a type is specified.
Choose a Cartan subalgebra $\hfr$ and a Borel subalgebra $\borel$ containing it.
Write $\borel=\hfr\oplus\npos$ and $\g=\nneg\oplus\hfr\oplus\npos$ for the resulting triangular decomposition.
For $\g=\mathfrak{sl}_{n+1}(\C)$ or $\mathfrak{sp}_{2n}(\C)$ we take the diagonal Cartan subalgebra and the upper triangular Borel subalgebra.
Let $G$ be the simply connected complex group with Lie algebra $\g$ and $B$ its Borel subgroup with Lie algebra $\borel$.
Write $R^+$ for the set of positive roots.
Let $\alpha_1,\ldots,\alpha_n$ be the simple roots and, in type $C_n$, let $\varepsilon_i$ denote the $i$-th diagonal coordinate on $\hfr$.
For a positive root $\alpha$, write $h_\alpha$ for its coroot and $h_i=h_{\alpha_i}$ for the simple coroots in the standard numbering, with $\alpha_n=2\varepsilon_n$ in type $C_n$.
For each $\alpha\in R^+$ choose a nonzero root vector $f_\alpha\in\g_{-\alpha}$ and $e_\alpha\in\g_\alpha$ with $[e_\alpha,f_\alpha]=h_\alpha$.
Let $P$ be the weight lattice, $P^+$ the set of dominant weights, and $\omega_1,\ldots,\omega_n$ the fundamental weights.
Set $\rho=\omega_1+\cdots+\omega_n$.
For $\nu\in P$, let $\C_\nu$ denote the one-dimensional $B$-module of weight $\nu$.

For $\lambda\in P^+$, let $V(\lambda)$ be the finite-dimensional irreducible $\g$-module of highest weight $\lambda$, with highest weight vector $v_\lambda$.
For a $\g$-module $V$ and $\nu\in P$, write $V_\nu$ for its $\nu$-weight space.

\subsection{Current algebras and the fusion product}
Grade $\g[t]=\g\otimes_\C\C[t]$ by $\deg(x\otimes t^r)=r$ and write $U(\g[t])_{\le d}$ for the sum of the homogeneous pieces of degree at most $d$.
For a $\g$-module $V$ and $a\in\C$, write $V_a$ for the evaluation module on which the current $x\otimes p(t)$ acts by $p(a)x$.
For distinct $a,b\in\C$, the tensor product $V(\lambda)_a\otimes V(\mu)_b$ is cyclic with generator $w_{\lambda,\mu}=v_\lambda\otimes v_\mu$.

\begin{definition}[B.~Feigin and S.~Loktev {\cite{FL}}]\label{def:fusion}
The \emph{fusion filtration} of $V(\lambda)_a\otimes V(\mu)_b$ is given by $\mathcal F_{\lambda,\mu}^{\le -1}=0$ and $\mathcal F_{\lambda,\mu}^{\le d}=U(\g[t])_{\le d}w_{\lambda,\mu}$ for $d\ge0$.
The \emph{fusion product} is the associated graded $\g[t]$-module
\[
 V(\lambda)_a*V(\mu)_b=\bigoplus_{d\ge0}\mathcal F_{\lambda,\mu}^{\le d}/\mathcal F_{\lambda,\mu}^{\le d-1},
\]
generated by the class $\bar w_{\lambda,\mu}$ of $w_{\lambda,\mu}$ in degree zero.
\end{definition}
An affine change $t\mapsto ct+e$ with $c\ne0$ carries any ordered pair of distinct points to any other.
It preserves the filtration and scales $x\otimes t^r$ by $c^r$ on the associated graded, which is absorbed by rescaling the graded pieces.
We write $F_{\lambda,\mu}$ for the resulting module and $F_{\lambda,\mu}[d]$ for its degree-$d$ piece.
Semisimplicity gives $F_{\lambda,\mu}\cong_{\g}V(\lambda)\otimes V(\mu)$.

\subsection{The defining relations and the canonical quotient}
With $r_{\lambda,\mu}(\alpha)=\min\{\lambda(h_\alpha),\mu(h_\alpha)\}$, define $M_{\lambda,\mu}$ by a cyclic generator $v$ of degree zero and the relations \cite[\S2.1]{FFLe}
\begin{equation}\label{rel}
\begin{aligned}
 \npos[t]v &=0, &
 (h\otimes t^r)v &= \delta_{r0}(\lambda+\mu)(h)v
                    && (h\in\hfr,\ r\ge 0),\\
 (\nneg\otimes t^2\C[t])v&=0, &
 f_\alpha^{\,(\lambda+\mu)(h_\alpha)+1}v&=0 &&(\alpha>0),\\
 &&(f_\alpha\otimes t)^{\,1+r_{\lambda,\mu}(\alpha)}v&=0 &&(\alpha>0).
\end{aligned}
\end{equation}
The exponent in the last relation can be read off on $V(\lambda)_a\otimes V(\mu)_b$.
There $f_\alpha\otimes(t-a)$ acts by $(b-a)(1\otimes f_\alpha)$ and $f_\alpha\otimes(t-b)$ by $(a-b)(f_\alpha\otimes1)$.
Both elements have leading term $f_\alpha\otimes t$, and their powers with exponents $\mu(h_\alpha)+1$ and $\lambda(h_\alpha)+1$, respectively, kill the tensor of highest weight vectors.
The truncation follows in the same way from $\g\otimes(t-a)(t-b)\C[t]$, which annihilates the evaluation tensor product.
This gives the following quotient in every type \cite[\S5.4]{Venkatesh}.

\begin{lemma}\label{lem:quotient}
For $\lambda,\mu\in P^+$ there is a unique surjective homomorphism of graded $\g[t]$-modules
\[
 \pi_{\lambda,\mu}:M_{\lambda,\mu}\twoheadrightarrow F_{\lambda,\mu},\qquad v\longmapsto\bar w_{\lambda,\mu}.
\]
\end{lemma}

\begin{conjecture}[E.~Feigin, {\cite[Conjecture~2.3]{FFLe}}]\label{conj:feigin}
Assume that $\g$ is simple.
For $\lambda,\mu\in P^+$, the map $\pi_{\lambda,\mu}:M_{\lambda,\mu}\to F_{\lambda,\mu}$ is an isomorphism of graded $\g[t]$-modules.
\end{conjecture}

\subsection{PBW filtration}
Let $U_{\le k}(\nneg)$ be spanned by products of at most $k$ elements of $\nneg$.
The PBW filtration $V(\lambda)_{\le k}=U_{\le k}(\nneg)v_\lambda$ is $\borel$-stable, since commuting an element of $\borel$ past the factors preserves the length bound.
With $V(\lambda)_{\le-1}=0$, put
\[
 \gr_{\PBW}^k V(\lambda)=V(\lambda)_{\le k}/V(\lambda)_{\le k-1},\qquad
 S=\gr_{\PBW} U(\nneg)\cong\Sym(\g/\borel).
\]
Here $S$ carries the action induced by the adjoint action of $B$ on $\g/\borel$.
The class $\bar v_\lambda$ of $v_\lambda$ generates $\gr_{\PBW}V(\lambda)$ over $S$.
Writing $J_\lambda=\operatorname{Ann}_S(\bar v_\lambda)$ gives $\gr_{\PBW}V(\lambda)\cong\C_\lambda\otimes(S/J_\lambda)$ as graded $\borel$-modules, with the twist accounting for the weight of $\bar v_\lambda$.

In types $A_n$ and $C_n$ put
\[
 \Phi=\{\alpha\in R^+:h_\alpha=h_i+\cdots+h_j\text{ for some }1\le i\le j\le n\}.
\]
\begin{theorem}[Feigin--Fourier--Littelmann, {\cite[Theorem~A]{FFL}, \cite[Theorem~A]{FFLC}}]\label{thm:pbw-annihilator}
In types $A_n$ and $C_n$, the annihilator of $\bar v_\lambda$ is given for every $\lambda\in P^+$ by
\begin{equation}\label{fflideal}
 J_\lambda=\sum_{\alpha\in\Phi}S\bigl(U(\npos)\cdot f_\alpha^{\,\lambda(h_\alpha)+1}\bigr).
\end{equation}
\end{theorem}
Here $S(U(\npos)\cdot f_\alpha^{\,\lambda(h_\alpha)+1})$ denotes the ideal generated by the indicated $U(\npos)$-submodule.
In type $C_n$ the roots in \eqref{fflideal} are $\varepsilon_i-\varepsilon_j$ for $i<j$ and $2\varepsilon_i$.
Their coroots are $h_i+\cdots+h_{j-1}$ and $h_i+\cdots+h_n$, respectively.
For every positive root $\beta$ the root string through $v_\lambda$ gives $f_\beta^{\,\lambda(h_\beta)+1}\in J_\lambda$.
In particular all the omitted powers follow from \eqref{fflideal}.

\subsection{A presentation of the dual of the section space}
Fix $\lambda,\mu\in P^+$ and let $v$ generate the truncated local Weyl module $W_2(\lambda+\mu)$ defined by the first two lines of \eqref{rel}.
Since the degree-one currents commute on this module and $(\borel\otimes t)v=0$, the following linear map is independent of the lifts $x_i$ of $\bar x_i\in\g/\borel$.
\[
 \psi_{\lambda+\mu}:S\longrightarrow W_2(\lambda+\mu),\qquad
 \bar x_1\cdots\bar x_d\longmapsto(x_1\otimes t)\cdots(x_d\otimes t)v.
\]
Let $M^{\PBW}_{\lambda,\mu}$ be the quotient by the $\g[t]$-submodule generated by $\psi_{\lambda+\mu}(J_\lambda+J_\mu)$.
Write $\bar\psi_{\lambda,\mu}:S/(J_\lambda+J_\mu)\to M^{\PBW}_{\lambda,\mu}$ for the induced map.

By PBW, $M^{\PBW}_{\lambda,\mu}[d]$ is a quotient of $\Sym^d(\g)\otimes V(\lambda+\mu)$, so its $\g$-action integrates to $G$.
Moving the constant currents to the left shows that the vectors $g\,\bar\psi_{\lambda,\mu}(q)$ with $g\in G$ and $q\in S/(J_\lambda+J_\mu)$ span $M^{\PBW}_{\lambda,\mu}$.
Thus a linear form $\ell$ is determined by the functions $g\mapsto\ell(g\,\bar\psi_{\lambda,\mu}(q))$.
We identify these families with sections of a homogeneous bundle on $G/B$.

Since $B$ is connected, the $\borel$-stable ideals $J_\lambda,J_\mu$ are $B$-stable.
We set
\[
 T_{\lambda,\mu,d}=\C_{\lambda+\mu}\otimes\bigl(S/(J_\lambda+J_\mu)\bigr)_d,\qquad
 H_{\lambda,\mu,d}=\Ind_B^G(T_{\lambda,\mu,d}^*),
\]
and $H_{\lambda,\mu}=\bigoplus_{d\ge0}H_{\lambda,\mu,d}$.
A section $f\in H_{\lambda,\mu,d}$ is a regular map $G\to T_{\lambda,\mu,d}^*$ satisfying $f(gb)(u)=f(g)(bu)$ for $b\in B$ and $u\in T_{\lambda,\mu,d}$.
Multiplication on the fibre gives the degree-one currents on the dual.
For $y\in\g$ define $D_y:H_{\lambda,\mu,d+1}\to H_{\lambda,\mu,d}$ by
\[
 (D_y f)(g)(u)=f(g)\bigl(\overline{\operatorname{Ad}(g^{-1})y}\,u\bigr).
\]
The $B$-equivariance of multiplication $(\g/\borel)\otimes T_{\lambda,\mu,d}\to T_{\lambda,\mu,d+1}$ gives the same transformation law for $D_y f$.
The operators commute and satisfy $gD_yg^{-1}=D_{\operatorname{Ad}(g)y}$.
Thus $H_{\lambda,\mu}^*$ is a graded $\g[t]$-module with $y\otimes t$ acting by the transpose $D_y^*$ and $\g\otimes t^2\C[t]$ by zero.

Write $\eta_{\lambda,\mu,d}:T_{\lambda,\mu,d}\to H_{\lambda,\mu,d}^*$ for the dual of evaluation at $eB$.
Thus $\eta_{\lambda,\mu,d}(u)(f)=f(1)(u)$.

\begin{lemma}\label{upper}
For $\lambda,\mu\in P^+$ the following hold.
\begin{enumerate}
\renewcommand{\labelenumi}{\textup{(\roman{enumi})}}
\setlength{\itemsep}{2pt}\setlength{\parskip}{0pt}
\item There is a unique isomorphism of graded $\g[t]$-modules $M^{\PBW}_{\lambda,\mu}\xrightarrow{\sim}H_{\lambda,\mu}^*$ sending the cyclic generator to $\eta_{\lambda,\mu,0}(1)$.
\item The map $\pi_{\lambda,\mu}$ of Lemma~\ref{lem:quotient} factors as
\[
 M_{\lambda,\mu}\twoheadrightarrow M^{\PBW}_{\lambda,\mu}
 \xrightarrow{\ \sim\ }H_{\lambda,\mu}^*\twoheadrightarrow F_{\lambda,\mu},
\]
where each arrow is a graded $\g[t]$-homomorphism preserving the cyclic generators.
\item In types $A_n$ and $C_n$ the first arrow is an isomorphism.
The first two lines of \eqref{rel} together with the relations $(f_\alpha\otimes t)^{1+r_{\lambda,\mu}(\alpha)}v=0$ for $\alpha\in\Phi$ define $M_{\lambda,\mu}$.
\end{enumerate}
\end{lemma}
\begin{proof}
For the middle arrow we match cyclic generators and then prove injectivity by turning linear forms into sections.
By definition,
\[
 (y\otimes t)\eta_{\lambda,\mu,d}(u)=\eta_{\lambda,\mu,d+1}(\bar y u).
\]
Thus $\eta_{\lambda,\mu,0}(1)$ generates all $\eta_{\lambda,\mu,d}(T_{\lambda,\mu,d})$ under the degree-one currents.
Their $G$-translates span $H_{\lambda,\mu}^*$ since a section vanishing at every point is zero.
By Borel--Weil, $\eta_{\lambda,\mu,0}(1)$ is a highest weight vector of weight $\lambda+\mu$ in $H_{\lambda,\mu,0}^*\cong V(\lambda+\mu)$.
The displayed formula gives both $(\borel\otimes t)\eta_{\lambda,\mu,0}(1)=0$ and the relations from $J_\lambda+J_\mu$, hence a surjection $M^{\PBW}_{\lambda,\mu}\twoheadrightarrow H_{\lambda,\mu}^*$.

For injectivity, recall the spanning property above.
For $\ell\in M^{\PBW}_{\lambda,\mu}[d]^*$ put
\[
 s_\ell(g)(1\otimes q)=\ell\bigl(g\,\bar\psi_{\lambda,\mu}(q)\bigr)\qquad\bigl(q\in(S/(J_\lambda+J_\mu))_d\bigr).
\]
This defines a section in $H_{\lambda,\mu,d}$ since $b\,\bar\psi_{\lambda,\mu}(q)=(\lambda+\mu)(b)\bar\psi_{\lambda,\mu}(b\cdot q)$ for $b\in B$.
Since the vectors $g\,\bar\psi_{\lambda,\mu}(q)$ span, $\ell\mapsto s_\ell$ is injective, proving equality of dimensions.

For the first arrow, the root strings in the two factors give $f_\alpha^{1+r_{\lambda,\mu}(\alpha)}\in J_\lambda+J_\mu$.
For the last arrow, we check that $J_\lambda+J_\mu$ annihilates the fusion generator under substitution.
On $V(\lambda)_a\otimes V(\mu)_b$, the current $x\otimes(t-a)$ acts by $(b-a)(1\otimes x)$.
Consequently
\begin{equation}\label{eq:pbw-fusion-filtration}
 \mathcal F_{\lambda,\mu}^{\le d}=U(\g)\bigl(v_\lambda\otimes V(\mu)_{\le d}\bigr).
\end{equation}
Indeed, the substitution gives the inclusion from right to left.
Conversely, each positive-degree current acts as a sum of a diagonal action and an action on the second factor, and we can move all diagonal actions to the left (cf.\ \cite[(3.3)]{FFJMT}).
For $q\in(J_\mu)_d$, a lift to words of length $d$ in $\nneg$ sends $v_\mu$ into $V(\mu)_{\le d-1}$.
Replacing $x$ by $x\otimes(t-a)$ in these words therefore gives a vector in $\mathcal F_{\lambda,\mu}^{\le d-1}$.
Passing to degree $d$ gives the required relation, and interchanging the factors treats $J_\lambda$.
The composite is $\pi_{\lambda,\mu}$ since it sends $v$ to $\bar w_{\lambda,\mu}$.

Finally, in types $A_n$ and $C_n$ impose the last line of \eqref{rel} only for $\alpha\in\Phi$ and denote the resulting generator by $v'$.
The composite of $\psi_{\lambda+\mu}$ with this quotient map has an ideal as kernel since the degree-one currents commute, and the ideal is $\npos$-stable since $\npos v'=0$.
By \eqref{fflideal} the imposed powers therefore generate all of $J_\lambda+J_\mu$ as an $\npos$-stable ideal.
Hence $v\mapsto v'$ defines a map back from $M^{\PBW}_{\lambda,\mu}$, so both quotient maps through $M_{\lambda,\mu}$ are isomorphisms.
\end{proof}

\section{The dual fusion algebra}\label{section:ring}
We realize multiplication first by polynomial functions and then by initial forms along the diagonal.

\subsection{Multiplication}\label{subsec:multiplication}
Normalize each Cartan inclusion $V(\nu+\eta)\hookrightarrow V(\nu)\otimes V(\eta)$ by $v_{\nu+\eta}\mapsto v_\nu\otimes v_\eta$.
Applying it at both points and interchanging the middle factors gives a $\g[t]$-map
\[
 V(\lambda+\lambda')_a\otimes V(\mu+\mu')_b\hookrightarrow
 \bigl(V(\lambda)_a\otimes V(\mu)_b\bigr)\otimes
 \bigl(V(\lambda')_a\otimes V(\mu')_b\bigr).
\]
On the target we use the tensor product filtration of the two fusion filtrations from Definition~\ref{def:fusion},
\[
 \mathcal T^{\le k}=\sum_{p+q=k}\mathcal F_{\lambda,\mu}^{\le p}\otimes\mathcal F_{\lambda',\mu'}^{\le q}\qquad(k\ge0),\qquad \mathcal T^{\le -1}=0.
\]
Under the diagonal action, $x\otimes t^r$ acts on one factor at a time, raising its filtration degree by at most $r$.
Since the Cartan map sends the cyclic vector to $w_{\lambda,\mu}\otimes w_{\lambda',\mu'}\in\mathcal T^{\le0}$, it takes $\mathcal F_{\lambda+\lambda',\mu+\mu'}^{\le k}$ into $\mathcal T^{\le k}$.
Passing to the associated graded in degree $k$ gives
\[
 F_{\lambda+\lambda',\mu+\mu'}[k]\longrightarrow
 \mathcal T^{\le k}/\mathcal T^{\le k-1}
 \cong\bigoplus_{p+q=k}F_{\lambda,\mu}[p]\otimes F_{\lambda',\mu'}[q].
\]
The identification from right to left sends $[u]\otimes[v]$ to $[u\otimes v]$.
Changing either representative by a term of lower filtration degree changes the tensor by an element of $\mathcal T^{\le k-1}$.
Choosing bases adapted to the two filtrations shows that the tensors of total degree $k$ give bases on both sides.

\begin{definition}[Dual fusion algebra]\label{def:dual-fusion}
The \emph{dual fusion algebra} is the $P^+\times P^+\times\mathbb Z_{\ge0}$-graded vector space
\[
 \mathcal{A}=\bigoplus_{\lambda,\mu\in P^+,\,d\ge0}\mathcal{A}_{\lambda,\mu,d},\qquad \mathcal{A}_{\lambda,\mu,d}:=F_{\lambda,\mu}[d]^*,
\]
with multiplication
\[
 \mathcal A_{\lambda,\mu,d}\otimes\mathcal A_{\lambda',\mu',e}
 \longrightarrow\mathcal A_{\lambda+\lambda',\mu+\mu',d+e}
\]
dual to the $(d,e)$-component of the preceding map for $k=d+e$.
\end{definition}

Write $\mathcal A_{\lambda,\mu}=\bigoplus_{d\ge0}\mathcal A_{\lambda,\mu,d}=F_{\lambda,\mu}^*$.
If either weight is zero, only fusion degree zero occurs.
The Cartan maps are coassociative and symmetric under interchange of the two target factors, so multiplication is associative and commutative with unit in $\mathcal A_{0,0}$.

\subsection{Evaluation and vanishing along the diagonal}\label{subsec:diagonal}
By polarization, a linear form on $(S/(J_\lambda+J_\mu))_d$ is determined by its values on $x^d/d!$ for $x\in\g/\borel$.
We regard these values as a homogeneous polynomial in $x$.
Writing $\bar w_{\lambda,\mu}$ for the fusion generator, Lemma~\ref{upper} sends $\ell\in F_{\lambda,\mu}[d]^*$ to the section
\begin{equation}\label{eq:fusion-evaluation}
 s_\ell(g,x)=\ell\left(g\,\frac{(x\otimes t)^d}{d!}\bar w_{\lambda,\mu}\right),
 \qquad g\in G,\quad x\in\g/\borel.
\end{equation}
Here any lift of $x$ to $\g$ gives the same value since $(\borel\otimes t)\bar w_{\lambda,\mu}=0$ and the degree-one currents commute.
The transformation law for sections reads
\[
 s_\ell(gb',x)=(\lambda+\mu)(b')\,s_\ell(g,b'\cdot x)\qquad(b'\in B).
\]

\recalltheorem{main:domain}{%
The dual fusion algebra $\mathcal A$ is an integral domain.%
}
\begin{proof}
Evaluation separates elements in each bidegree by Lemma~\ref{upper}, with the fusion degree recorded by the polynomial degree in $x$.
Different bidegrees can give the same functions, as happens for $(\omega_i,0)$ and $(0,\omega_i)$.
We record the two weights in the group algebra of $P\times P$, with basis elements $e^{(\lambda,\mu)}$, and obtain an injection
\begin{equation}\label{eq:theta}
 \Theta:\mathcal A\hookrightarrow \mathcal R=\C[G\times(\g/\borel)]\otimes\C[P\times P],
 \qquad \ell\longmapsto s_\ell\,e^{(\lambda,\mu)}.
\end{equation}
The Cartan map sends the cyclic vector to the tensor of the two cyclic vectors.
Expanding the divided power of $x\otimes t$ on this tensor gives $s_{\ell\ell'}=s_\ell s_{\ell'}$ by the binomial formula.
Thus $\Theta$ is multiplicative and $\mathcal R$ is a Laurent polynomial ring over a domain.
\end{proof}

We next interpret \eqref{eq:fusion-evaluation} as an initial form along the diagonal $\Delta\subset X\times X$, where $X=G/B$.

Put $\cL_\lambda=G\times^B\C_{-\lambda}$ and $L_{\lambda,\mu}=\cL_\lambda\boxtimes\cL_\mu$.
By Borel--Weil, $H^0(X\times X,L_{\lambda,\mu})=(V(\lambda)\otimes V(\mu))^*$.
For fixed $\lambda,\mu$, we filter this space by order of vanishing along $\Delta$.
If $\mathcal I_\Delta$ is the ideal sheaf of $\Delta$, the $r$-th step is
\[
 \Gamma_{\lambda,\mu}^{\ge r}=H^0(X\times X,\mathcal I_\Delta^r L_{\lambda,\mu}).
\]
\begin{lemma}\label{jets}
Let $\lambda,\mu\in P^+$ and $d\ge0$.
\begin{enumerate}
\renewcommand{\labelenumi}{\textup{(\roman{enumi})}}
\setlength{\itemsep}{2pt}\setlength{\parskip}{0pt}
\item Under the Borel--Weil identification $H^0(X\times X,L_{\lambda,\mu})\cong(V(\lambda)_a\otimes V(\mu)_b)^*$,
\[
 \Gamma_{\lambda,\mu}^{\ge d}=\bigl(\mathcal F_{\lambda,\mu}^{\le d-1}\bigr)^\perp.
\]
\item The induced isomorphisms $\Gamma_{\lambda,\mu}^{\ge d}/\Gamma_{\lambda,\mu}^{\ge d+1}\cong F_{\lambda,\mu}[d]^*$ combine to an isomorphism of $P^+\times P^+\times\mathbb Z_{\ge0}$-graded algebras
\[
 \operatorname{gr}_\Delta\Bigl(\bigoplus_{\lambda,\mu\in P^+}H^0(X\times X,L_{\lambda,\mu})\Bigr)\cong\mathcal A.
\]
\end{enumerate}
\end{lemma}
\begin{proof}
Let $\ell\in(V(\lambda)\otimes V(\mu))^*$.
Fix the first flag $gB$ and write the second as $g\exp(x)B$ for $x\in\nneg$ near $0$.
In the resulting local trivialization, the section corresponding to $\ell$ under Borel--Weil is given by $x\mapsto\ell(gv_\lambda\otimes g\exp(x)v_\mu)$.
Thus
\[
 \left.\frac{d^r}{dz^r}\right|_{z=0}\ell\bigl(gv_\lambda\otimes g\exp(zx)v_\mu\bigr)
 =\ell\bigl(gv_\lambda\otimes gx^r v_\mu\bigr).
\]
Since $x$ gives local coordinates transverse to $\Delta$, the section vanishes to order at least $d$ along $\Delta$ precisely when these derivatives vanish for all $g\in G$, $x\in\nneg$ and $0\le r<d$ (cf.\ \cite[\nopp I.7.10(1)]{Jantzen}).
For $d\ge1$, the powers $x^r$ with $0\le r<d$ span $U_{\le d-1}(\nneg)$ by polarization and the PBW theorem.
Hence the vectors $gv_\lambda\otimes gx^r v_\mu$ span the $(d-1)$-st step of the fusion filtration by \eqref{eq:pbw-fusion-filtration}.
This proves (i), including $d=0$ since $\mathcal F_{\lambda,\mu}^{\le -1}=0$ (cf.\ \cite[Proposition~3.3, (3.2.8)]{Hague}).
Taking successive quotients gives (ii) since the dual Cartan maps multiply sections.
More explicitly, if $\ell\in\Gamma_{\lambda,\mu}^{\ge d}$ induces $u\in F_{\lambda,\mu}[d]^*$, then the coefficient of $z^d$ in the above expansion is $(b-a)^{-d}s_u(g,x)$, by the action of $x\otimes(t-a)$ on the tensor product.
\end{proof}

Since $\operatorname{Pic}(X\times X)=P\oplus P$ and $L_{\lambda,\mu}$ has nonzero global sections precisely when both weights are dominant, the direct sum in Lemma~\ref{jets}(ii) is the Cox ring of $X\times X$.
Thus
\[
 \mathcal A\cong\operatorname{gr}_\Delta\Cox(X\times X).
\]

For a nonzero section $f$ of $L_{\lambda,\mu}$ let $\operatorname{ord}_\Delta f$ be the largest $d$ with $f\in\Gamma_{\lambda,\mu}^{\ge d}$.
The class of $f$ in $\Gamma_{\lambda,\mu}^{\ge d}/\Gamma_{\lambda,\mu}^{\ge d+1}$ is its \emph{initial form} $\operatorname{in}_\Delta f$.
At the generic point of $\Delta$ this is the first nonzero homogeneous term in coordinates transverse to $\Delta$.
Since these terms multiply in a polynomial ring over the function field of $\Delta$, orders add and $\operatorname{in}_\Delta(fg)=\operatorname{in}_\Delta(f)\operatorname{in}_\Delta(g)$.

For $G=\mathrm{SL}_2$ with fundamental weight $\omega$, the sections of $L_{\omega,\omega}$ on $\mathbb P^1\times\mathbb P^1$ are bilinear forms.
Their restrictions to the diagonal are the binary quadratics $V(2\omega)^*$.
The kernel is spanned by the determinant $q=x_1y_2-x_2y_1$, which vanishes to order one along the diagonal.
Thus the only nonzero fusion pieces are $F_{\omega,\omega}[0]\cong V(2\omega)$ and $F_{\omega,\omega}[1]\cong\C$.
In every bidegree, vanishing to order at least $r$ along the diagonal means divisibility by $q^r$.
The associated graded algebra is therefore
\begin{equation}\label{eq:rank-one-fusion}
 \mathcal A\cong\bigl(\C[x_1,x_2,y_1,y_2]/(q)\bigr)[z],
\end{equation}
where $z$ is the initial form of $q$ in fusion degree one.

For general $G$, we work with the split model of $X$ over $\mathbb Z$.
We will reduce modulo $p$ twice, first to compute a vanishing order and then to test injectivity on graded pieces.
For a field $K$ write $\Gamma_{\lambda,\mu,K}^{\ge r}$ for the sections of $L_{\lambda,\mu}$ vanishing to order at least $r$ along the diagonal over $K$.

\begin{lemma}\label{lem:diagonal-base-change}
Fix $\lambda,\mu\in P^+$ and $d\ge0$.
There are integral lattices $\Gamma_{\lambda,\mu,\mathbb Z}^{\ge r}$ for $r=d,d+1$ such that
\[
 \Gamma_{\lambda,\mu,\mathbb Z}^{\ge r}\otimes_{\mathbb Z}K
 \cong \Gamma_{\lambda,\mu,K}^{\ge r}\qquad(r=d,d+1)
\]
for $K=\C$ and for $K=\overline{\mathbb F}_p$ with $p$ sufficiently large depending on $(\lambda,\mu,d)$.
The same holds for the quotient, so the graded piece has the same dimension in both characteristics.
These identifications respect multiplication in any fixed finite set of multidegrees.
\end{lemma}
\begin{proof}
The tensor product of the two integral dual Weyl lattices gives the full space of sections after base change by \cite[\nopp II.8.8--8.9]{Jantzen}.
Choose integral root subgroup coordinates on the opposite big cell of $X$ and trivialize the line bundles there.
Write the coordinates of the two flags on this cell as $\mathbf x$ and $\mathbf x+\mathbf y$, so that $\Delta$ is given by $\mathbf y=0$.
Define $\Gamma_{\lambda,\mu,\mathbb Z}^{\ge r}$ as the kernel of the coefficient map
\[
 f\longmapsto \bigl([\mathbf x^\nu\mathbf y^\tau]f(\mathbf x,\mathbf x+\mathbf y)\bigr)_{|\tau|<r}.
\]
This test suffices globally since each successive normal term is a section of a vector bundle on $\Delta$ and is determined on a dense open set.
Only finitely many coefficients occur on a lattice basis, so the map is an integer matrix.
A nonzero minor of maximal rank stays nonzero outside finitely many primes, while all larger minors vanish identically.
The integral kernel is saturated because the target is free.
Its reduction therefore injects into the kernel modulo $p$, and the rank calculation shows that their dimensions agree.
The quotient of the two kernels is torsion-free, being a subgroup of the image of the coefficient map for $r=d+1$.
Thus the quotient commutes with base change as well.
Products of sections restrict to products of integral polynomials on the cell.
For finitely many multidegrees we can exclude the union of the exceptional sets of primes.
\end{proof}
\section{Finite generation and the Gorenstein property}\label{subsec:gorenstein}
Recall that $X=G/B$.
In rank at least two we realize $\mathcal A$ as a quotient of the Cox ring of $Y=\mathrm{Bl}_\Delta(X\times X)$.
We use the same Frobenius splitting twice.
Here it will show that $Y$ is of Fano type, giving us control of its Cox ring.
In Section~\ref{section:descent} we use the factors of the splitting section to construct regular sequences in $\mathcal A$.

\subsection{Anticanonical sections in types A and C}
Write $\omega_{X\times X}$ for the canonical bundle.
In characteristic $p$ a section of $\omega_{X\times X}^{1-p}$ acts by multiplication followed by the Frobenius trace, giving a map $F_*\cO_{X\times X}\to\cO_{X\times X}$ for the absolute Frobenius $F$.
It splits Frobenius up to scalar if it sends $1$ to a nonzero constant.
In local coordinates $z_i$ with the coordinate volume form, the trace sends $\prod_i z_i^{p\beta_i+p-1}$ to $\prod_i z_i^{\beta_i}$ and kills all other monomials.
It satisfies $\operatorname{Tr}(f^p q)=f\operatorname{Tr}(q)$.

\begin{lemma}\label{lem:flag-section}
In types $A_n$ and $C_n$ there is an anticanonical section $\sigma$ on $X\times X$, defined over $\mathbb Z$, with $\operatorname{ord}_\Delta\sigma=\dim X$.
For all sufficiently large primes $p$, its reduction raised to the power $p-1$ splits Frobenius up to scalar over $\overline{\mathbb F}_p$.
\end{lemma}
\begin{proof}
Represent the two flags by elements of $G$ with columns $u_i$ and $w_i$ and write $U_j=u_1\wedge\cdots\wedge u_j$, $W_j=w_1\wedge\cdots\wedge w_j$, with $U_0=W_0=1$.
For an exterior product of degree $j$, write $[\ ]_{\mathrm{top}}$ and $[\ ]_{\mathrm{bot}}$ for its coordinates on the first and last $j$ rows.
In both types we write $\sigma=\prod_{j=1}^{2n+1}D_j$.

In type $A_n$ put $N=n+1$ and let $\mathsf R$ reverse the $N$ coordinates.
Take $D_j$ to be the lower left $j\times j$ minor of the matrix with successive pairs of columns $\binom{\mathsf R u_i}{u_i},\binom{0}{w_i}$ for $1\le i\le N$.
This is the construction of Lauritzen--Thomsen \cite[\S4]{LT}.
Their Theorem~5.3(iii) and its proof \cite[pp.~2562--2563]{LT} give the anticanonical weight and the splitting with maximal multiplicity along $\Delta$.

In type $C_n$, Thomsen constructs a splitting with maximal multiplicity in each positive characteristic.
We need a single product of integral minors whose $(p-1)$-st power gives such a splitting.
Use a symplectic basis ordered $e_1,\ldots,e_n,e_{-n},\ldots,e_{-1}$ with $\langle e_i,e_{-j}\rangle=\delta_{ij}$ for $i,j>0$.
Set
\[
 D_j=\begin{cases}
 [U_{\lceil j/2\rceil}\wedge W_{\lfloor j/2\rfloor}]_{\mathrm{bot}}&1\le j<n,\\
 [U_{\lceil j/2\rceil}\wedge W_{\lfloor j/2\rfloor}]_{\mathrm{top}}&n\le j\le 2n,\\
 [W_n]_{\mathrm{bot}}&j=2n+1.
 \end{cases}
\]
Each fundamental weight occurs twice on each flag, so the product is anticanonical.
Section~\ref{subsec:plucker-initial} lists the five factors and their vanishing orders for $\mathrm{Sp}_4$.

We use the numbering of \href{https://arxiv.org/abs/1009.0479}{arXiv:1009.0479}, write $n$ for Thomsen's $m$ and interchange the two flags throughout.
Let $V$ be the defining module of $\mathrm{Sp}_{2n}$ and $\mathrm{St}$ its Steinberg module.
Thomsen's map $\bar\eta:\mathrm{St}\otimes\mathrm{St}\to H^0(X\times X,\omega_{X\times X}^{1-p})$ uses two equivariant embeddings \cite[(36)--(40)]{ThomsenC},
\[
 \mathrm{St}\hookrightarrow\bigotimes_{j=1}^{n}(\wedge^j V^*)^{\otimes(p-1)},\qquad
 \mathrm{St}\hookrightarrow\bigotimes_{j=n}^{2n-1}(\wedge^j V^*)^{\otimes(p-1)}.
\]
By \cite[Lemma~7.1 and \S9.1]{ThomsenC}, the mixed factors evaluate the degree-$j$ forms on $U_{\lceil j/2\rceil}\wedge W_{\lfloor j/2\rfloor}$.
Thomsen's embeddings \cite[(36), (37)]{ThomsenC} each supply a degree-$n$ form.
As explained after \cite[(39)]{ThomsenC}, we may evaluate the first on $W_n$ (Thomsen's map $\bar\eta_{n,0}$) and the second on the mixed wedge.
The volume form on $U_n\wedge W_n$ supplies $D_{2n}$.

Start with $v_-\otimes v_-$ as in the proof of \cite[Lemma~9.4]{ThomsenC}, before specializing either flag.
In both embeddings the lowest weight vector $v_-$ maps, up to scalar, to the tensor of the forms selecting the first $j$ rows in each degree $j$ \cite[\S2.5]{ThomsenC}.
Choose a representative $\dot w_0$ of the longest Weyl group element and put $v_+=\dot w_0 v_-$.
Since the two embeddings are separately equivariant, passing to $v_+\otimes v_-$ reverses the row order in the first tensor alone, up to signs.
Evaluating on two independent lower unitriangular matrices thus gives, for some $c_p\ne0$,
\[
 \bar\eta(v_+\otimes v_-)=c_p\Biggl(
 \underbrace{D_{2n+1}\prod_{j=1}^{n-1}D_j}_{\text{Thomsen (36), last rows}}\,
 \underbrace{\prod_{j=n}^{2n-1}D_j}_{\text{Thomsen (37), first rows}}\,
 \underbrace{\vphantom{\prod_{j=n}^{2n-1}}D_{2n}}_{\text{volume}}
 \Biggr)^{p-1}=c_p\sigma^{p-1}.
\]
Since both flags vary, the identity holds on the product of the two big cells and hence on all of $X\times X$ by density.
By \cite[Theorem~9.5]{ThomsenC} the image of $\bar\eta$ contains a splitting, so evaluation of the associated Frobenius maps at $1$ gives, up to Frobenius twist, a nonzero invariant pairing on $\mathrm{St}$ \cite[\S\S3.4--3.5]{ThomsenC}.
Simplicity makes this pairing perfect, and $v_+$ can pair nontrivially only with the lowest weight line.
Hence $\sigma^{p-1}$ splits up to scalar.
To compute the order, subtract $u_i$ from $w_i$ for $1\le i\le\lfloor j/2\rfloor$ in $D_j$, $j\le 2n$, on the big cell.
These columns vanish on $\Delta$, so $\operatorname{ord}_\Delta D_j\ge\lfloor j/2\rfloor$.
The bounds sum to $n^2=\dim X$.
By the trace formula above, only the term with exponent $p-1$ in each transverse variable can contribute on $\Delta$.
A higher order for $\sigma$ would therefore contradict the splitting.

In both types $\sigma$ therefore has order $\dim X$ modulo all sufficiently large primes.
By Lemma~\ref{lem:diagonal-base-change} its order over $\C$ is the same, since a nonzero integral initial form remains nonzero modulo all but finitely many primes.
\end{proof}

\subsection{The Cox ring of the blow-up}
A projective variety $Y$ is of \emph{Fano type} if some effective $\mathbb Q$-divisor $D$ makes $(Y,D)$ Kawamata log terminal with $-(K_Y+D)$ ample.
A pair is Kawamata log terminal if all its log discrepancies are positive and log canonical if they are all nonnegative.
For a smooth projective variety $Y$ with free Picard group, choose line bundles representing a basis of $\operatorname{Pic}(Y)$.
Writing these bundles as $L_1,\ldots,L_r$, we have $\Cox(Y)=\bigoplus_{\mathbf m\in\mathbb Z^r} H^0(Y,\bigotimes_i L_i^{m_i})$ with multiplication induced by tensor product.

\begin{proposition}\label{prop:blowup-cox}
Let $Y$ be the blow-up of $X\times X$ along the diagonal.
In types $A_n$ and $C_n$ with $n\ge2$, the Cox ring of $Y$ is a finitely generated Gorenstein domain.
\end{proposition}
\begin{proof}
It suffices to prove that $Y$ is of Fano type.
Its Cox ring is then finitely generated by \cite[Corollary~1.3.2]{BCHM}, and its spectrum has canonical singularities and a Cartier canonical divisor by \cite[Theorem~2]{Braun}.
Since canonical singularities in characteristic zero are rational, the ring is Cohen--Macaulay.
Its canonical module is invertible, so the ring is Gorenstein.

Write $\pi:Y\to X\times X$ for the blow-up and $E$ for its unique exceptional divisor.
The variety $X\times X$ is Fano since its anticanonical bundle $L_{2\rho,2\rho}$ is ample.
Write $a_E(X\times X,D)$ for the log discrepancy of $E$ with respect to the pair $(X\times X,D)$.
By \cite[Lemma~2.13]{FFMP}, the blow-up is therefore of Fano type if there is an effective $D\sim -K_{X\times X}$ such that
\[
 (X\times X,D)\text{ is log canonical}\qquad\text{and}\qquad a_E(X\times X,D)<1.
\]
We take $D=\operatorname{div}\sigma$ from Lemma~\ref{lem:flag-section}.
Its order along $\Delta$ gives the inequality, and the splitting gives log canonicity.

Let $c=\operatorname{codim}_{X\times X}\Delta=\dim X$ and let $\widetilde D$ be the strict transform of $D$.
Since $\sigma$ vanishes to order $c$ along $\Delta$, we have
\[
 K_Y=\pi^*K_{X\times X}+(c-1)E,\qquad \pi^*D=\widetilde D+cE.
\]
Combining the two formulas gives
\[
 K_Y+\widetilde D+E=\pi^*(K_{X\times X}+D).
\]
Thus $E$ has coefficient one in the boundary on $Y$, so $a_E(X\times X,D)=1+(c-1)-c=0<1$.

To prove log canonicity, reduce modulo $p$ and normalize the splitting $\tau_\sigma$ given by $\sigma^{p-1}$ so that $\tau_\sigma(1)=1$.
Write $X_p$ for the reduction of $X$ and $D_p$ for the reduction of $D$ on $X_p\times X_p$.
Let $f$ be the local equation of $D_p$ in a trivialization of $\omega_{X_p\times X_p}^{-1}$.
The splitting extends to sections with a pole of order at most $p-1$ along $D_p$, since locally the normalized trace gives
\[
 \tau_\sigma\!\left(\frac{g}{f^{p-1}}\right)
 =\operatorname{Tr}\!\left(f^{p-1}\frac{g}{f^{p-1}}\right)
 =\operatorname{Tr}(g).
\]
Iterating this retraction $e$ times gives a retraction of
\[
 \cO_{X_p\times X_p}\longrightarrow (F^e)_*\cO_{X_p\times X_p}((p^e-1)D_p),
\]
since the allowed pole order is $(p-1)(1+p+\cdots+p^{e-1})=p^e-1$.
For all sufficiently large $p$ this holds for every $e\ge1$, so $(X\times X,D)$ is of dense $F$-pure type and hence log canonical by Hara--Watanabe \cite[Theorem~3.9]{HW}.
This proves that $Y$ is of Fano type.
\end{proof}

\recalltheorem{main:gorenstein}{%
In types $A_n$ and $C_n$, the dual fusion algebra $\mathcal A$ is finitely generated and Gorenstein, hence Cohen--Macaulay.%
}
\begin{proof}
The rank-one case follows from \eqref{eq:rank-one-fusion}.
For $n\ge2$ write $\pi:Y\to X\times X$ for the blow-up along $\Delta$ and $s_E$ for the canonical section of its exceptional divisor $E$.
We will use the two isomorphisms
\begin{equation}\label{cox}
 \mathcal A\cong\operatorname{gr}_\Delta\Cox(X\times X)\cong\Cox(Y)/(s_E).
\end{equation}
The first isomorphism follows from Lemma~\ref{jets}(ii).
For the second, a section vanishes to order at least $d\ge0$ along $\Delta$ precisely when its pullback to $Y$ is divisible by $s_E^d$.
Quotienting by $s_E$ thus amounts to taking successive quotients of the vanishing filtration.

Since $\Delta$ is smooth of codimension at least two, $\operatorname{Pic}(Y)=\pi^*\operatorname{Pic}(X\times X)\oplus\mathbb Z[E]$.
Grade $\pi^*L_{\lambda,\mu}(-dE)$ by $(\lambda,\mu,d)$ and put $\Gamma_{\lambda,\mu}^{\ge d}=H^0(X\times X,L_{\lambda,\mu})$ for $d\le0$.
With $\zeta$ an indeterminate, the Cox ring is the extended Rees algebra of the diagonal filtration (cf.\ \cite[Proposition~5.2]{HKL}),
\[
 \Cox(Y)\cong
 \bigoplus_{\lambda,\mu\in P^+,\,d\in\mathbb Z}
 \Gamma_{\lambda,\mu}^{\ge d}\,\zeta^d
 \ \subseteq\ \Cox(X\times X)[\zeta,\zeta^{-1}],\qquad s_E\longmapsto\zeta^{-1}.
\]
Indeed, for a section $f$ of $\pi^*L_{\lambda,\mu}(-dE)$, the product $fs_E^d$ on $Y\setminus E$ descends to $(X\times X)\setminus\Delta$ and extends uniquely to a section $\psi$ on $X\times X$ by normality.
Thus $\lambda,\mu$ must be dominant for $f\ne0$.
Conversely, $\pi^*\psi\,s_E^{-d}$ is regular precisely when $\operatorname{ord}_\Delta\psi\ge d$.
Indeed, in local coordinates transverse to $\Delta$ the first nonzero homogeneous term of $\psi$ has degree $\operatorname{ord}_\Delta\psi$ and gives the leading coefficient of $\pi^*\psi$ along $E$.
This proves the formula via $f\mapsto\psi\zeta^d$.

Since multiplication by $s_E$ lowers the last degree by one, we have
\[
 (s_E)_{\lambda,\mu,d}=\zeta^{-1}\Gamma_{\lambda,\mu}^{\ge d+1}\zeta^{d+1}
 =\Gamma_{\lambda,\mu}^{\ge d+1}\zeta^d.
\]
The quotient therefore has component $\Gamma_{\lambda,\mu}^{\ge d}/\Gamma_{\lambda,\mu}^{\ge d+1}$ in degree $(\lambda,\mu,d)$, proving the second isomorphism in \eqref{cox}.

In types $A_n$ and $C_n$, Proposition~\ref{prop:blowup-cox} shows that $\Cox(Y)$ is a finitely generated Gorenstein domain.
The quotient is therefore finitely generated, and since $s_E$ is a nonzerodivisor, it is Gorenstein by \cite[Proposition~3.1.19(b)]{BH} applied locally.
\end{proof}

\section{The presentation of the fusion product}\label{section:descent}

\recalltheorem{main}{\fusionpresentation}

By Lemma~\ref{upper} it suffices to show that $\mathcal A_{\lambda,\mu}=H_{\lambda,\mu}$.
Proposition~\ref{large} proves this in every type when one weight is sufficiently large relative to the other (cf.\ \cite[Theorem~6.1]{Four} in type $A$).
To descend to arbitrary pairs, increase either weight while keeping the fusion degree fixed.

Given $\varphi\in H_{\lambda,\mu,d}$, we have
\[
 s^k \varphi\in\mathcal A\qquad(k\gg0)
 \quad\text{for every }0\ne s\in\mathcal A_{\rho,0}\cup\mathcal A_{0,\rho}.
\]
Thus $\varphi=(s^k\varphi)/s^k$ is regular on the union of the principal open sets $D(s)$, the same open set for every $\lambda,\mu,d$.
Since $\mathcal A$ is Cohen--Macaulay, $\varphi$ extends to $\Spec\mathcal A$ once the complement has codimension at least two.
This reduces the descent to the height calculation in Proposition~\ref{prop:height-proof}.

\subsection{Equality for large highest weights}
\begin{proposition}\label{large}
Let $\lambda,\mu\in P^+$.
Suppose $\lambda+\gamma$ is dominant for every weight $\gamma$ of $V(\mu)$.
Then the canonical surjection $H_{\lambda,\mu}^*\twoheadrightarrow F_{\lambda,\mu}$ of Lemma~\ref{upper} is an isomorphism of graded $\g[t]$-modules.
\end{proposition}
\begin{proof}
Fix $\nu\in P^+$.
Every nonzero $\borel$-submodule of $V(\nu)$ contains the highest weight line.
Hence a $\borel$-map into $V(\nu)$ is determined by its restriction to weight $\nu$.
By Frobenius reciprocity \cite[\nopp I.3.4]{Jantzen} and the quotient $\C_\lambda\otimes\gr_{\PBW}^d V(\mu)\twoheadrightarrow T_{\lambda,\mu,d}$,
\[
 [H_{\lambda,\mu,d}^*:V(\nu)]=\dim\Hom_B(T_{\lambda,\mu,d},V(\nu))\le\dim(T_{\lambda,\mu,d})_\nu
 \le\dim(\gr_{\PBW}^d V(\mu))_{\nu-\lambda}.
\]
The right side sums to $\dim V(\mu)_{\nu-\lambda}$.
This is the multiplicity of $V(\nu)$ in $V(\lambda)\otimes V(\mu)$ by the Weyl character formula, since $\operatorname{ch}V(\mu)$ is Weyl invariant and every $\lambda+\gamma$ is dominant.
Since $H_{\lambda,\mu,d}^*$ surjects onto $F_{\lambda,\mu}[d]$ by Lemma~\ref{upper}, equality holds in each degree.
\end{proof}

\subsection{Reduction to a question about denominators}

\begin{lemma}\label{denom}
Let $\g$ be of type $A_n$ or $C_n$ and $\lambda,\mu\in P^+$.
There is an integer $k_0$ depending only on $\lambda,\mu$ such that for $k\ge k_0$, $d\ge0$ and $\varphi\in H_{\lambda,\mu,d}$,
\[
 \begin{aligned}
 s^k\varphi&\in\mathcal A_{\lambda+k\rho,\mu,d} &&\text{for every }s\in\mathcal A_{\rho,0},\\
 s^k\varphi&\in\mathcal A_{\lambda,\mu+k\rho,d} &&\text{for every }s\in\mathcal A_{0,\rho}.
 \end{aligned}
\]
\end{lemma}
\begin{proof}
For $s\in\mathcal A_{\rho,0}$, \eqref{fflideal} gives $J_{\lambda+k\rho}\subseteq J_\lambda$, so multiplication by $s^k$ sends $\varphi$ into $H_{\lambda+k\rho,\mu,d}$.
This equals $\mathcal A_{\lambda+k\rho,\mu,d}$ by Proposition~\ref{large} once every $\lambda+k\rho+\gamma$ with $\gamma$ a weight of $V(\mu)$ is dominant.
The second case is symmetric.
Both dominance conditions depend only on the two highest weights, so a single $k_0$ suffices.
\end{proof}

For $s\ne0$, the embedding \eqref{eq:theta} identifies $(s^k\varphi)/s^k$ with $\varphi\,e^{(\lambda,\mu)}$.
Thus it is independent of $s,k$, and we identify $\varphi$ with this element of $\Frac(\mathcal A)$.
To place it in each height-one localization, consider the ideal
\begin{equation}\label{pure}
  I=(\mathcal A_{\rho,0},\mathcal A_{0,\rho})\subseteq\mathcal A.
\end{equation}

\subsection{Pl\"ucker relations and initial forms along the diagonal}\label{subsec:plucker-initial}
We use the odd factors of $\sigma$ in Lemma~\ref{lem:flag-section}.
With $\omega_0=\omega_{n+1}=0$, put
\[
 \delta_k=D_{2k+1},\qquad \deg_{\mathrm{bi}}\delta_k=(\omega_{k+1},\omega_k),\qquad
 \xi_k=\operatorname{in}_\Delta\delta_k\qquad(0\le k\le n).
\]
The end factors $\delta_0$ and $\delta_n$ are coordinates of $U_1$ and $W_n$, respectively.
The orders of the odd factors are
\[
 \operatorname{ord}_\Delta\delta_k=
 \begin{cases}
  \min(k,n-k) & \text{in type } A_n,\\
  k & \text{in type } C_n,\quad k<n,\\
  0 & \text{in type } C_n,\quad k=n.
 \end{cases}
\]
In type $C_n$ the lower bounds $\lfloor j/2\rfloor$ for $j\le 2n$ from the proof of Lemma~\ref{lem:flag-section} already sum to $\dim X$.
They are therefore sharp, and $D_{2n+1}$ has order zero.

In type $A_n$ with $j\le N=n+1$, the minor $D_j$ uses only the lower half of the matrix.
It is the coordinate of $U_{\lceil j/2\rceil}\wedge W_{\lfloor j/2\rfloor}$ on the last $j$ rows up to sign, so column subtraction gives the same bound.

For $j>N$ put $r=2N-j$.
The matrix in Lemma~\ref{lem:flag-section} has determinant $\pm1$, so Jacobi's complementary minor identity expresses $D_j$, up to sign, as the lower left $r\times r$ minor of its inverse.
With $\mathsf R$ denoting coordinate reversal and $(u_i^\vee),(w_i^\vee)$ the dual bases, the inverse is
\[
 (x,y)\longmapsto \bigl(u_i^\vee(\mathsf R x),\,w_i^\vee(y-\mathsf R x)\bigr)_{i=1}^N.
\]
Read the last $r$ entries at $y=0$ backwards.
They evaluate $-w_N^\vee,u_N^\vee,-w_{N-1}^\vee,u_{N-1}^\vee,\ldots$ on $\mathsf R x$.
As $x$ runs through the first $r$ coordinate vectors, $\mathsf R x$ runs through the last $r$ in reverse order.
The reversed dual bases $(w_N^\vee,\ldots,w_1^\vee)$ and $(u_N^\vee,\ldots,u_1^\vee)$ represent the annihilator flags in the opposite order.
Write $U'_a,W'_b$ for the wedges of their first $a,b$ vectors, respectively.
Transposing the minor gives
\[
 D_j=\pm[U'_{\lceil r/2\rceil}\wedge W'_{\lfloor r/2\rfloor}]_{\mathrm{bot}}.
\]
Taking annihilators preserves the diagonal, so column subtraction gives order at least $\lfloor r/2\rfloor$.
For $j=2k+1>N$ the two wedge degrees are therefore $n-k+1$ and $n-k$.
All bounds are sharp since $\sum_{j=1}^{2N-1}\lfloor\min(j,2N-j)/2\rfloor=N(N-1)/2=\dim X$.

For example, for $\mathrm{Sp}_4$ the five factors of $\sigma$ are
\[
 [U_1]_{\mathrm{bot}},\quad [U_1\wedge W_1]_{\mathrm{top}},\quad
 [U_2\wedge W_1]_{\mathrm{top}},\quad [U_2\wedge W_2]_{\mathrm{top}},\quad [W_2]_{\mathrm{bot}}.
\]
Their orders are $0,1,1,2,0$.
Of the three odd factors $\delta_0,\delta_1,\delta_2$, the first and last give $\xi_0$ and $\xi_2$ by restriction to $\Delta$.
On the big cell $\xi_1$ is the class of $[U_2\wedge(w_1-u_1)]_{\mathrm{top}}$ modulo $\mathcal I_\Delta^2$.

For $1\le k\le n$, let $\mathfrak l_k$ and $\mathfrak r_k$ be the ideals generated by the Pl\"ucker coordinates of the first and second flags, respectively, in weight $\omega_k$.
Their generating spaces are $\mathcal A_{\omega_k,0}$ and $\mathcal A_{0,\omega_k}$.
We set $\mathfrak l_0=\mathfrak r_{n+1}=\mathcal A$ to include the two end factors.

Suppose a prime contains $\mathfrak l_{k+1}$.
The first inclusion below forces it to contain $\mathfrak l_k$ unless it contains $\xi_k$.
On the second flag the indices run in the opposite direction.
In Proposition~\ref{prop:height-proof} we use these two implications to force two distinct initial forms into any prime containing $I$.
Lemma~\ref{lem:initial-forms} will show that they form a regular sequence.

\begin{lemma}\label{lem:lt-plucker-exchange}
In types $A_n$ and $C_n$ we have
\[
 \xi_k\mathfrak l_k\subseteq \mathfrak l_{k+1}\quad(0\le k<n),\qquad
 \xi_k\mathfrak r_{k+1}\subseteq \mathfrak r_k\quad(1\le k\le n).
\]
\end{lemma}
\begin{proof}
The inclusions at $k=0$ and $k=n$ follow from the two end factors.
For $1\le k<n$ we first prove both inclusions for any coordinate of $U_{k+1}\wedge W_k$ of order $k$.

Let $V$ be the defining representation and use the exterior coproduct
\[
 C:\bigwedge^{k+1}V\longrightarrow\bigwedge^k V\otimes V,\qquad
 C(v_1\wedge\cdots\wedge v_{k+1})=\sum_i(-1)^{i-1}v_{\widehat i}\otimes v_i,
\]
where $v_{\widehat i}$ omits the $i$-th vector.
For the first inclusion apply the linear map
\[
 \bigwedge^{k+1}V\otimes\bigwedge^{2k}V\longrightarrow
 \bigwedge^k V\otimes\bigwedge^{2k+1}V,\qquad
 A\otimes B\longmapsto\sum_i A_i\otimes(x_i\wedge B),\quad C(A)=\sum_i A_i\otimes x_i.
\]
It sends $U_{k+1}\otimes(U_k\wedge W_k)$ to $U_k\otimes(U_{k+1}\wedge W_k)$, since only $i=k+1$ survives and the two signs cancel.
As $U_k\wedge W_k$ vanishes to order at least $k$, every coordinate of the degree-$k$ initial term retains a factor from $\mathfrak l_{k+1}$.

For the second inclusion write $C(W_{k+1})=\sum_i B_i\otimes x_i$.
The tensor $\sum_i(U_{k+1}\wedge B_i)\otimes x_i$ is linear in $W_{k+1}$ and vanishes to order at least $k$ by subtracting the corresponding $u_j$ from each of the $k$ columns in $B_i$.
Wedging its last factor on the right with $W_k$ gives $(U_{k+1}\wedge W_k)\otimes W_{k+1}$, again with only the last summand surviving.
Taking degree $k$ now leaves a factor from $\mathfrak r_k$.

For $2k+1>N$ in type $A_n$ put $\ell=n-k$.
Use primes for the corresponding initial forms and ideals on the reversed pair of annihilator flags.
By the calculation above, $\xi_k$ is up to sign the pullback of $\xi'_\ell$ on the two annihilator flags.
Complementary Pl\"ucker coordinates identify $\mathfrak l'_a$ with $\mathfrak r_{N-a}$ and $\mathfrak r'_a$ with $\mathfrak l_{N-a}$.
Since $N-\ell=k+1$, the inclusion $\xi'_\ell\mathfrak l'_\ell\subseteq\mathfrak l'_{\ell+1}$ becomes $\xi_k\mathfrak r_{k+1}\subseteq\mathfrak r_k$.
The other inclusion gives $\xi_k\mathfrak l_k\subseteq\mathfrak l_{k+1}$.
\end{proof}

\begin{lemma}\label{lem:initial-forms}
Choose distinct indices $i,j\in\{1,\ldots,2n+1\}$ and put $\delta=D_i$, $\delta'=D_j$ in the factorization of $\sigma$ from Lemma~\ref{lem:flag-section}.
Let $\xi=\operatorname{in}_\Delta\delta$ and $\xi'=\operatorname{in}_\Delta\delta'$.
Then multiplication by $\xi'$ on $\mathcal A/(\xi)$ is injective.
\end{lemma}
\begin{proof}
Suppose $x=\xi'u=\xi v\ne0$ with $u,v$ homogeneous.
We need $\xi\xi'\mid x$, for then cancelling $\xi'$ gives $u\in(\xi)$.
We already have $\xi\xi'\mid x^2$, hence $\xi\xi'\mid x^p$ in characteristic $p$.
We use the splitting to recover $x$ from $x^p$ while retaining both factors.

Work first over $\overline{\mathbb F}_p$ for $p$ sufficiently large, in the associated graded ring of the diagonal filtration on sections.
By Lemma~\ref{lem:diagonal-base-change}, $\xi,\xi'$ remain nonzero in their respective degrees after excluding finitely many primes, so they reduce to the initial forms of the reduced factors.
It is a domain since orders add at the generic point of $\Delta$ as in Section~\ref{subsec:diagonal}.
By Lemma~\ref{lem:flag-section} we can normalize the trace so that $\tau_\sigma=\operatorname{Tr}(\sigma^{p-1}\,\cdot\,)$ splits Frobenius.
Maximal vanishing gives \cite[Definition~2.2 and Lemma~2.12]{LT}
\[
 \tau_\sigma(\mathcal I_\Delta^{pe+1})\subseteq\mathcal I_\Delta^{e+1}\qquad(e\ge0).
\]
Indeed, in the $c=\dim X$ transverse coordinates a term surviving the trace has total degree $p\sum_i\beta_i+c(p-1)$ and maps to one of degree $\sum_i\beta_i$.
The input has order at least $pe+1+c(p-1)$ after multiplication by $\sigma^{p-1}$, so $\sum_i\beta_i\ge e+1$.
Twisting by a line bundle $L$ gives the same estimate on sections of $L^{\otimes p}$, with $\tau_\sigma(f^p)=f$ for $f\in H^0(L)$.

Lift $x$ to a section $f$ of order $e$ of the corresponding line bundle $L$, and let $M$ be the line bundle of $\delta\delta'$.
The identity $x^p=\xi\xi'uvx^{p-2}$ gives, on lifting $uvx^{p-2}$ to a section $q$ of $L^{\otimes p}\otimes M^{-1}$,
\[
 f^p=\delta\delta' q+r,\qquad r\in H^0(L^{\otimes p}\otimes\mathcal I_\Delta^{pe+1}).
\]
Since $\delta\delta'$ divides $\sigma$, the product $\sigma^{p-1}\delta\delta' q$ is divisible by $(\delta\delta')^p$.
Pulling this $p$-th power out of the trace gives
\[
 f=\tau_\sigma(f^p)=\delta\delta'\,\operatorname{Tr}\!\left((\sigma/(\delta\delta'))^{p-1}q\right)+\tau_\sigma(r).
\]
The argument of the trace is a section of $\omega_{X\times X}^{1-p}\otimes(L\otimes M^{-1})^{\otimes p}$, so its trace is a global section of $L\otimes M^{-1}$.
Since $\tau_\sigma(r)$ vanishes to order at least $e+1$, taking initial forms in degree $e$ gives $\xi\xi'\mid x$.

For a triple $\gamma=(\lambda,\mu,d)$ write $\mathcal A_\gamma=\mathcal A_{\lambda,\mu,d}$.
To pass to $\C$, fix the multidegree $\gamma$ of $u$ and put $\alpha=\deg\xi$, $\beta=\deg\xi'$.
We take components outside $P^+\times P^+\times\mathbb Z_{\ge0}$ to be zero.
Consider
\[
 \mathcal A_\gamma\oplus\mathcal A_{\gamma+\beta-\alpha}
 \longrightarrow\mathcal A_{\gamma+\beta},\qquad (u,v)\longmapsto\xi'u-\xi v.
\]
Its kernel contains the pairs $(\xi w,\xi' w)$ with $w\in\mathcal A_{\gamma-\alpha}$, a subspace of dimension $\dim\mathcal A_{\gamma-\alpha}$ since multiplication by $\xi$ is injective.
In characteristic $p$ these pairs exhaust the kernel by the divisibility just proved.
By Lemma~\ref{lem:diagonal-base-change}, for all sufficiently large $p$ the four dimensions are unchanged and the matrix of this map reduces to the corresponding matrix modulo $p$.
Its rank over $\C$ is at least its rank modulo $p$, so the kernel over $\C$ has dimension at most $\dim\mathcal A_{\gamma-\alpha}$.
The pairs $(\xi w,\xi' w)$ attain this bound, proving the assertion.
\end{proof}

\subsection{The height of the ideal and the proof of Theorem~\ref{main}}
In the $\mathrm{Sp}_4$ example, $\rho=\omega_1+\omega_2$, so Cartan multiplication gives $I=\mathfrak l_1\mathfrak l_2+\mathfrak r_1\mathfrak r_2$.
Suppose, for instance, that a prime $\mathfrak p\supseteq I$ contains $\mathfrak r_2$ and that $u\in\mathfrak l_1\setminus\mathfrak p$.
Then $\xi_2\in\mathfrak r_2\subseteq\mathfrak p$, and $u\mathfrak l_2\subseteq I$ forces $\mathfrak l_2\subseteq\mathfrak p$.
By Lemma~\ref{lem:lt-plucker-exchange}, $u\xi_1\in\mathfrak l_2$, so $\xi_1\in\mathfrak p$ as well.
Thus $\xi_1,\xi_2$ form a regular sequence in $\mathcal A_{\mathfrak p}$ by Lemma~\ref{lem:initial-forms}.

\begin{proposition}\label{prop:height-proof}
In types $A_n$ and $C_n$, the ideal $I$ of \eqref{pure} has height at least two.
\end{proposition}
\begin{proof}
In rank one \eqref{eq:rank-one-fusion} gives $\mathcal A/I=\C[z]$ and $\operatorname{ht}I=3$.
Otherwise let $\mathfrak p\supseteq I$ be prime.
Since $\rho=\sum_k\omega_k$, the products $\mathfrak l_1\cdots \mathfrak l_n$ and $\mathfrak r_1\cdots \mathfrak r_n$ are contained in $I\subseteq\mathfrak p$.
By primality each product has a factor contained in $\mathfrak p$.
Choose
\[
 i=\min\{k:\mathfrak l_k\subseteq \mathfrak p\},\qquad j=\max\{k:\mathfrak r_k\subseteq \mathfrak p\}.
\]
If $i>j$, interchange the flags in the construction of $\sigma$ and in both lists.
This involution preserves $\Delta$ and its filtration, so both Lemma~\ref{lem:lt-plucker-exchange} and Lemma~\ref{lem:initial-forms} apply to the interchanged section.
The new minimum is at most the old $j$ and the new maximum at least the old $i$.
By Lemma~\ref{lem:lt-plucker-exchange},
\[
 \xi_{i-1}\mathfrak l_{i-1}\subseteq \mathfrak l_i\subseteq \mathfrak p,\qquad \xi_j \mathfrak r_{j+1}\subseteq \mathfrak r_j\subseteq \mathfrak p.
\]
Thus $\xi_{i-1},\xi_j\in \mathfrak p$ by the choice of $i,j$.
Since $i-1<j$, these initial forms come from distinct factors of $\sigma$.
The first is nonzero in the domain $\mathcal A$, and the second is a nonzerodivisor modulo the first by Lemma~\ref{lem:initial-forms}.
They form a regular sequence in $\mathcal A_{\mathfrak p}$, whence $\operatorname{ht}\mathfrak p\ge2$.
\end{proof}

\begin{proof}[Proof of Theorem~\ref{main} by descent]
For $\varphi\in H_{\lambda,\mu,d}$ and each height-one prime $\mathfrak p$, Proposition~\ref{prop:height-proof} supplies a generator $s$ of $I$ outside $\mathfrak p$.
Lemma~\ref{denom} gives $\varphi=(s^k\varphi)/s^k\in\mathcal A_{\mathfrak p}$ for $k\gg0$.

Write $\varphi=u/v$.
If $\varphi\notin\mathcal A$, the nonzero submodule generated by $u$ modulo $(v)$ has an associated prime $\mathfrak p$.
Since $\mathcal A$ is a Cohen--Macaulay domain by parts~\textup{(i)} and~\textup{(ii)} of Theorem~\ref{main:algebra}, $\dim\mathcal A_{\mathfrak p}=\operatorname{depth}\mathcal A_{\mathfrak p}=1$ as $v$ is regular and $(\mathcal A/(v))_{\mathfrak p}$ has depth zero.
But $u\notin v\mathcal A_{\mathfrak p}$, a contradiction.
Thus for all $\lambda,\mu\in P^+$ and $d\ge0$ we have
\begin{equation}\label{eq:dual-fusion-coefficients}
 \mathcal A_{\lambda,\mu,d}=H_{\lambda,\mu,d}.
\end{equation}
By Lemma~\ref{upper}, the dual of $\pi_{\lambda,\mu}$ is the inclusion in this equality.
This proves Theorem~\ref{main}.
\end{proof}

\subsection{Normality}\label{subsec:normality}
We express the condition on the fibre of $H_{\lambda,\mu}$ by degree bounds on lines.
Write $\partial_y$ for the directional derivative along $y\in\g/\borel$.
Under the differential pairing
\[
 \langle y_1\cdots y_d,\varphi\rangle=(\partial_{y_1}\cdots\partial_{y_d}\varphi)(0),
 \qquad y_1,\ldots,y_d\in\g/\borel,
\]
a polynomial $\varphi$ annihilates $Sy^{d+1}$ precisely when $\partial_y^{d+1}\varphi=0$, or equivalently $\deg_z \varphi(x+zy)\le d$ for all $x$.
The $B$-orbit of each weight vector $f_\alpha^{\nu(h_\alpha)+1}$ spans its $U(\npos)$-submodule.
Hence \eqref{fflideal} gives
\begin{equation}\label{eq:directional-tests}
 \varphi\in(S/J_\nu)^*\iff \deg_z \varphi(x+z\,b'\cdot f_\alpha)\le\nu(h_\alpha)\quad(x\in\g/\borel,\ b'\in B,\ \alpha\in\Phi).
\end{equation}
For the fibre $(S/(J_\lambda+J_\mu))^*=(S/J_\lambda)^*\cap(S/J_\mu)^*$ the bound is therefore $r_{\lambda,\mu}(\alpha)$.

\recalltheorem{main:normality}{%
In types $A_n$ and $C_n$, the dual fusion algebra $\mathcal A$ is normal.%
}

\begin{proof}
By \eqref{eq:theta}, $\mathcal A$ lies in the normal ring $\mathcal R$, a Laurent polynomial ring over the coordinate ring of the smooth variety $G\times(\g/\borel)$.
Thus the normalization of $\mathcal A$ lies in $\mathcal R$.
The torus $(\C^\times)^{2n}$ acting by bidegree preserves $\mathcal A$ and hence its normalization.
By linear independence of the torus characters, each bihomogeneous component is a linear combination of translates and hence also integral.
Consider a nonzero bihomogeneous element $\varphi\,e^{(\lambda,\mu)}$ of the normalization, where $\varphi$ is regular on $G\times(\g/\borel)$.
Taking the component of bidegree $(k\lambda,k\mu)$ in a monic equation of degree $k$ and cancelling the character gives
\[
 \varphi^k+\sum_{j=1}^k a_j \varphi^{k-j}=0,\qquad a_j\,e^{(j\lambda,j\mu)}\in\Theta(\mathcal A).
\]
Some $a_j$ is nonzero, so $j\lambda,j\mu$ and hence $\lambda,\mu$ are dominant.
Comparing bidegrees in $\varphi\,e^{(\lambda,\mu)}v=u$ with $u,v\in\mathcal A$ and $v\ne0$, we may take $u,v$ bihomogeneous.
Their transformation laws give $\varphi(gb',x)=(\lambda+\mu)(b')\varphi(g,b'\cdot x)$.
It remains to verify the degree bounds on the fibre.

Fix $g\in G$, $x\in\g/\borel$, $b'\in B$ and $\alpha\in\Phi$.
Restrict the equation to $(g,x+z\,b'\cdot f_\alpha)$.
Since $\mathcal A_{j\lambda,j\mu}\subseteq H_{j\lambda,j\mu}$, \eqref{eq:directional-tests} gives $\deg_z a_j\le j\,r_{\lambda,\mu}(\alpha)$.
If $r=\deg_z \varphi>r_{\lambda,\mu}(\alpha)$, then
\[
 \deg_z(a_j \varphi^{k-j})\le j\,r_{\lambda,\mu}(\alpha)+(k-j)r<kr=\deg_z \varphi^k
 \qquad(1\le j\le k),
\]
a contradiction.
Thus \eqref{eq:directional-tests} gives $\varphi\in H_{\lambda,\mu}=\mathcal A_{\lambda,\mu}$, as required.
\end{proof}

\section{Schur positivity and truncated local Weyl modules}\label{section:proofs}

\subsection{Schur positivity}
For pairs with fixed sum, the order in \cite[\S2.1]{CFS} compares the minima of the two weights on every positive coroot.
Here we need only $h=h_i+\cdots+h_j$.
Indeed, $\nu(h)=\nu_i-\nu_{j+1}$ in partition coordinates.
Since the sum is fixed, requiring both values $\lambda(h),\mu(h)$ to lie between $\lambda'(h)$ and $\mu'(h)$ is equivalent to comparing the minima.
Thus the polytope condition in Theorem~\ref{main:positivity} is equivalent to the inequalities of \cite[(2.1)]{FourOrder}
\[
 r_{\lambda',\mu'}(\alpha)\le r_{\lambda,\mu}(\alpha)\qquad(\alpha\in\Phi).
\]
This tests all positive coroots in type $A_n$ and fewer in type $C_n$.

In type $D_4$ with central node $2$, take $(\lambda,\mu)=(\omega_1+\omega_4,\omega_3)$ and $(\lambda',\mu')=(\omega_1+\omega_3,\omega_4)$.
On every consecutive sum of simple coroots the unprimed minimum is at least the primed one, but on the positive coroot $h_1+h_2+h_4$ the minima are $0$ and $1$, respectively.
Thus the interval test alone misses a comparison of exponents in \eqref{rel}.

\recalltheorem{main:positivity}{\fusionpositivity}

\begin{proof}
By Lemma~\ref{upper} it suffices to compare the powers in \eqref{rel} for $\alpha\in\Phi$.
Their exponents $1+r_{\lambda,\mu}(\alpha)$ weakly decrease from $(\lambda,\mu)$ to $(\lambda',\mu')$, and the other relations depend only on the sum.
Thus Theorem~\ref{main} gives the surjection by sending generator to generator, as in \cite[Lemma~9.1]{Four} for type $A_n$.

The character difference in each degree is the character of the kernel.
Summing gives the asserted positivity for symplectic Schur polynomials in type $C_n$.
In type $A_n$ an $\mathrm{SL}_{n+1}$-weight determines a partition up to full columns of height $n+1$, whose number is fixed by the total degree.
In $n+1$ variables we can also allow arbitrary last parts.
Subtracting the last part of each partition from all its parts preserves the interval conditions and removes the same power of $x_1\cdots x_{n+1}$ from both products, since $\lambda_{n+1}+\mu_{n+1}=\lambda'_{n+1}+\mu'_{n+1}$.
For the partitions in the statement, all four last parts are zero, so appending further zeros preserves the interval conditions.
Taking $n+1$ at least the total degree then gives Schur positivity for symmetric functions.
\end{proof}

For example, in type $C_2$ take the pairs $(\omega_1+\omega_2,\omega_1)$ and $(2\omega_1,\omega_2)$.
On $h_1,h_2,h_1+h_2$ the absolute differences of the two weights are $(0,1,1)$ for the first pair and $(2,1,1)$ for the second.
On the remaining positive coroot $h_1+2h_2$ they are $2$ and $0$, respectively, so the pairs are incomparable for the order defined by all positive coroots.
Theorem~\ref{main:positivity} therefore gives a graded surjection
\[
 F_{\omega_1+\omega_2,\omega_1}\twoheadrightarrow F_{2\omega_1,\omega_2}.
\]
Among the consecutive sums only $h_1$ gives a different exponent, so the kernel is generated by $(f_{\alpha_1}\otimes t)v$ in degree one, where $v$ generates the source.
The simple raising operators kill this vector of weight $2\omega_2$ since $(h_1\otimes t)v=0$ and $[e_{\alpha_2},f_{\alpha_1}]=0$.
By the Weyl dimension formula the kernel has dimension $16\cdot4-10\cdot5=14=\dim V(2\omega_2)$.
The kernel is therefore $V(2\omega_2)$ in degree one, giving the following identity for the graded character $\operatorname{ch}_q M=\sum_d q^d\operatorname{ch} M[d]$
\[
 \operatorname{ch}_q F_{\omega_1+\omega_2,\omega_1}
 -\operatorname{ch}_q F_{2\omega_1,\omega_2}
 =q\,\operatorname{ch}V(2\omega_2).
\]

\Needspace{21\baselineskip}
\subsection{Local Weyl modules for the truncated current algebra}

\recalltheorem{main:weyl}{\fusionweyl}

\begin{proof}
By Lemma~\ref{upper} it suffices to check the last line of \eqref{rel} for $h_\alpha=h_i+\cdots+h_j$.
The corresponding summands of $\lambda$ form a consecutive block, so
\[
 r_{\lambda^+,\lambda^-}(\alpha)=\lfloor\lambda(h_\alpha)/2\rfloor.
\]
For the cyclic vector $v$ of $W_2(\lambda)$ we have
\[
 e_\alpha(f_\alpha\otimes t)^rv=r(f_\alpha\otimes t)^{r-1}(h_\alpha\otimes t)v=0\qquad(r\ge1),
\]
since currents of degree one commute.
Whenever nonzero, $(f_\alpha\otimes t)^rv$ is therefore an $\mathfrak{sl}_2$-highest weight vector of weight $\lambda(h_\alpha)-2r\ge0$ by finite dimensionality.
Taking $r=1+\lfloor\lambda(h_\alpha)/2\rfloor$ gives the last relation in \eqref{rel}.
The first two lines of \eqref{rel} define $W_2(\lambda)$, so $W_2(\lambda)\cong M_{\lambda^+,\lambda^-}\cong F_{\lambda^+,\lambda^-}$ by Theorem~\ref{main}.
\end{proof}

\section*{AI methodology}
The author used ChatGPT for proof reading, literature searches, and language editing.
The author developed his own proofs of Lemmas~\ref{lem:flag-section} and~\ref{lem:initial-forms}.
He chose to present the alternative proofs suggested by ChatGPT because he found them easier to follow.
The author takes full responsibility for the content of this paper.

\printbibliography
\par\bigskip
\noindent\begin{minipage}{\linewidth}
\small
Chair of Algebra and Representation Theory, RWTH Aachen University\\
\href{mailto:fourier@art.rwth-aachen.de}{\texttt{fourier@art.rwth-aachen.de}}
\end{minipage}
\end{document}